\documentclass[pdflatex,sn-mathphys-num]{sn-jnl}

\usepackage{amsmath,amssymb,amsthm,xcolor}
\hypersetup{
  hidelinks,
  pdftitle={Discrete-Scalar Abstract Convex Structures on Real Vector Spaces},
  pdfauthor={Zhen-Yu Xiu},
  pdfsubject={Abstract convexity and weakly convexity-preserving vector operations},
  pdfkeywords={abstract convexity, factorwise WCP map, discrete scalar convexity, convex module, core quotient}
}

\numberwithin{equation}{section}

\newtheorem{theorem}{Theorem}[section]
\newtheorem{proposition}[theorem]{Proposition}
\newtheorem{lemma}[theorem]{Lemma}
\newtheorem{corollary}[theorem]{Corollary}
\theoremstyle{definition}
\newtheorem{definition}[theorem]{Definition}
\newtheorem{example}[theorem]{Example}
\theoremstyle{remark}
\newtheorem{remark}[theorem]{Remark}

\newcommand{\cC}{\mathcal{C}}
\newcommand{\cB}{\mathcal{B}}
\newcommand{\cD}{\mathcal{D}}
\newcommand{\cI}{\mathcal{I}}
\newcommand{\cR}{\mathcal{R}}
\newcommand{\cS}{\mathcal{S}}
\newcommand{\cT}{\mathcal{T}}
\newcommand{\Pow}{\mathcal{P}}
\newcommand{\Rd}{\mathbb{R}_{\mathrm d}}
\DeclareMathOperator{\co}{co}
\DeclareMathOperator{\Conv}{Conv}

\begin{document}

\title[Discrete-Scalar Abstract Convex Structures]
{Discrete-Scalar Abstract Convex Structures on Real Vector Spaces}

\author*[1]{\fnm{Zhen-Yu} \sur{Xiu}}
\email{xyz198202@163.com}

\affil[1]{\orgdiv{School of Mathematical Science},
  \orgname{Guangxi Minzu University},
  \orgaddress{\city{Nanning}, \postcode{530006}, \state{Guangxi},
  \country{China}}}

\abstract{
In  this paper, we study abstract convexities on a real vector space $V$ that are compatible,
in the weakly convexity-preserving (WCP) sense, with vector addition and
scalar multiplication when $\mathbb R$ carries the discrete convexity.  We
call this multivariable remotehood condition factorwise WCP.  The discrete
choice reduces scalar compatibility to convexity preservation by every
homothety $x\mapsto\lambda x$.  A general hull inclusion for factorwise WCP
maps then yields Minkowski-type hull formulas and inheritance results for
subspaces and finite products.  We prove that ordinary vector convexity
satisfies the addition axiom in arbitrary algebraic dimension.  In contrast,
if the scalar field carries its ordinary interval convexity, scalar
multiplication fails the analogous factorwise WCP condition on every nonzero
ordinarily convex real vector space.  For the zero core
$K=\co_V(\{0\})$, we show that $K$ is a linear subspace, every convex set is
$K$-saturated, and $V/K$ carries a canonical abstract convexity in which all
singletons are convex.  We characterize convexity-preserving linear maps by
their action on the cores and the induced maps on the corresponding
quotients.  Finally, we prove that the complement-closed compatible
convexities are precisely the coset convexities determined by linear
subspaces.}



\maketitle

\section{Introduction}\label{sec:introduction}

Abstract convexity isolates the closure properties shared by many families
of convex sets without presupposing a topology or a linear representation;
see van de Vel~\cite{vanDeVel1993}.  Convex remotehoods, developed in the
study of convex spaces by Yue, Yao, and Ho~\cite{YueYaoHo2022}, provide a
useful local language for such structures.

Throughout, abstract convexity is used in the sense of
van de Vel~\cite{vanDeVel1993}: besides being closed under arbitrary
intersections, the family of convex sets is closed under inclusion-directed
unions.  Thus the associated hull operator has finite character.  This
set-family notion should not be confused with the barycentric-calculus
notion originating with Stone~\cite{Stone1949}, which is a different
axiomatization of convex combination.  Earlier axiomatic and join-geometric
approaches to generalized convexity may be found
in~\cite{KayWomble1971,PrenowitzJantosciak1979}.

An important algebraic line of research asks which abstract convexities are
compatible with the basic operations of a given algebra.  Shi and Wei used
lattice interval operators to construct interval convexities on lattice
effect algebras and characterized convexity-preserving maps through
preservation of DC-net convergence~\cite{ShiWei2023}.  With respect to the
induced interval convexity, they proved that the partial operations $+$ and
$-$ are separately convexity-preserving on scale effect algebras.  They
also exhibited a lattice effect algebra for which these operations fail to
be jointly convexity-preserving in their DC-net-convergence sense.  Although
the separate-preservation theorem and the joint-failure example concern
different subclasses of effect algebras, together they underscore the need
to distinguish slice-wise preservation from genuinely joint preservation.

Dong and Shi encountered a complementary rigidity phenomenon for
MV-algebras: requiring MV-addition and the involution to be simultaneously
convexity-preserving forces the convexity to be trivial.  They therefore
introduced weakly convexity-preserving maps through convex remotehoods and
obtained nontrivial weak convex MV-algebras, including the standard
MV-algebra with its interval convexity~\cite{DongShi2023}.  An and Shi later
used WCP maps to formulate convex rings, convex fields, and convex
modules~\cite{AnShi2026}.

The multivariable WCP condition used here is precisely the remotehood
condition introduced in~\cite{DongShi2023} and subsequently adopted for
rings, fields, and modules in~\cite{AnShi2026}.  We call it
\emph{factorwise WCP} only to distinguish it from the unary WCP condition on
a Cartesian product equipped with the rectangular product convexity.  The
distinction is substantial: unary WCP on that product is equivalent to CP,
and CP of vector addition forces the vector convexity to be trivial, whereas
factorwise WCP admits nontrivial examples.

We consider the real-vector-space instance of the convex-module framework
of~\cite{AnShi2026} in which the scalar field has the discrete convexity.
This specialization does not change the underlying notion of convex module.
It makes the scalar-action axiom equivalent to CP of every fixed homothety,
while the compatibility of vector addition remains genuinely multivariable.
The resulting problem is to determine which abstract convexities on a real
vector space satisfy these two requirements and what linear information can
be recovered from them.

The results specific to this setting begin with two model cases.  Ordinary
vector convexity makes addition factorwise WCP in every algebraic dimension,
whereas ordinary interval convexity on the scalar field is incompatible with
the scalar action on every nonzero ordinarily convex vector space.  A hull
principle for factorwise WCP maps leads to formulas for finite linear
combinations and to inheritance results for subspaces and finite products.
The second part of the paper studies the zero core $K=\co_V(\{0\})$.  We
prove that its cosets are exactly the classes of points indistinguishable by
convex sets, construct the canonical $S_1$ quotient $V/K$, characterize CP
linear maps through the corresponding quotient maps, and classify the
compatible convexities that are closed under complements.

Section~\ref{sec:preliminaries} fixes the abstract-convexity and WCP
terminology.  Section~\ref{sec:discrete-scalar} introduces the
discrete-scalar model and proves the basic positive and negative examples.
Section~\ref{sec:affine} develops the hull calculus and its stability under
subspaces and finite products.  Section~\ref{sec:core} treats the core
quotient, CP linear maps, and complement-closed convexities.
Section~\ref{sec:conclusion} concludes with several open problems.

\section{Preliminaries on abstract convexity and factorwise WCP}
\label{sec:preliminaries}

Throughout, ``convex'' means convex in the abstract sense defined below
unless ``ordinary'' is stated explicitly.
In particular, directed-union closure is part of our convention.
All vector spaces are over $\mathbb R$, and no topology is assumed.

We recall the convention of van de Vel~\cite{vanDeVel1993}.
\begin{definition}\label{def:convexity}
A \emph{convexity} on a
nonempty set $X$ is a family
$\cC_X\subseteq\Pow(X)$ satisfying:
\begin{enumerate}
  \item[(C1)] $\varnothing,X\in\cC_X$;
  \item[(C2)] arbitrary intersections of members of $\cC_X$ belong to
  $\cC_X$;
  \item[(C3)] the union of every inclusion-directed subfamily of $\cC_X$
  belongs to $\cC_X$.
\end{enumerate}
Here inclusion-directed means that every two members are contained in a
third member of the same subfamily.
The pair $(X,\cC_X)$ is an \emph{abstract convex space}, and
\[
  \co_X(A)=\bigcap\{C\in\cC_X:A\subseteq C\}
\]
is the convex hull of $A\subseteq X$.
\end{definition}

The directed-union axiom implies that the convex-hull operator has finite
character:
\begin{equation}\label{eq:finite-character}
  \co_X(A)
  =
  \bigcup_{\substack{F\subseteq A\\ F\text{ finite}}}
  \co_X(F).
\end{equation}
Indeed, the finite hulls form an inclusion-directed family. Their union is
convex, contains $A$, and is contained in $\co_X(A)$.

For finitely many convex spaces, write
\[
  \mathop{\boxtimes}_{i=1}^{n}\cC_i
  =\left\{\prod_{i=1}^{n}C_i:C_i\in\cC_i\right\}.
\]
We call this the finite rectangular product family.

\begin{proposition}\label{prop:rectangular-convexity}
Let $n\geq1$.  For abstract convex spaces $(X_i,\cC_i)$,
$1\leq i\leq n$, the family
$\boxtimes_{i=1}^{n}\cC_i$ is an abstract convexity on
$\prod_{i=1}^{n}X_i$.
\end{proposition}

\begin{proof}
The empty set and the whole product are convex rectangles, and arbitrary
intersections of convex rectangles are again convex rectangles.  Let
\[
  \{R_\alpha:\alpha\in J\},
  \qquad R_\alpha=\prod_{i=1}^{n}C_{i,\alpha},
\]
be inclusion-directed.  If every $R_\alpha$ is empty, then so is their union.
Otherwise, discard the empty members.  For nonempty rectangles, inclusion is
coordinatewise; hence each family $\{C_{i,\alpha}:\alpha\in J\}$ is
inclusion-directed and
$E_i:=\bigcup_\alpha C_{i,\alpha}$ belongs to $\cC_i$.

Clearly $\bigcup_\alpha R_\alpha\subseteq\prod_iE_i$.  Conversely, if
$x\in\prod_iE_i$, choose $\alpha_i$ with
$x_i\in C_{i,\alpha_i}$ for each $i$.  Since there are only finitely many
coordinates, directedness gives an index $\gamma$ for which
$R_{\alpha_i}\subseteq R_\gamma$ for every $i$.  Thus $x\in R_\gamma$, and
therefore
\[
  \bigcup_\alpha R_\alpha=\prod_{i=1}^{n}E_i.
\]
This proves closure under inclusion-directed unions.
\end{proof}

This rectangular convexity is \emph{not} used to turn an $n$-variable WCP
map into a unary WCP map.  Complements are taken in the relevant ambient
space and denoted by $A^c$.

We use the following CP and factorwise WCP terminology.  The
remotehood formulation of WCP is due to Dong and Shi~\cite{DongShi2023} and
is used for convex rings and modules in~\cite{AnShi2026}; the adjective
``factorwise'' is added here only to emphasize the role of the individual
input convexities.

\begin{definition}\label{def:wcp}
A map $g:(X,\cC_X)\to(Y,\cC_Y)$ is
\emph{convexity-preserving} (CP) if
$g^{-1}(D)\in\cC_X$ for every $D\in\cC_Y$.  A bijection $g$ is a
\emph{convex isomorphism} if both $g$ and $g^{-1}$ are CP.
Following~\cite{YueYaoHo2022}, a set $C\in\cC_X$ is called a
\emph{convex remotehood} (CR) of $x\in X$ if $x\notin C$; the family of
all such sets is denoted by $\cR_x$.

For a positive integer $n$, a map $f:\prod_{i=1}^{n}X_i\to Y$ is
\emph{weakly convexity-preserving} (WCP), in the \emph{factorwise sense},
if, for every
$x=(x_1,\ldots,x_n)$ and $D\in\cR_{f(x)}$, there are
$C_i\in\cR_{x_i}$ such that
\begin{equation}\label{eq:wcp}
  f\left(\prod_{i=1}^{n}C_i^c\right)\subseteq D^c.
\end{equation}
\end{definition}

\begin{remark}\label{rem:factorwise}
For $n\geq2$, Definition~\ref{def:wcp} is genuinely multivariable.  It is
not the unary WCP condition for
$f:(\prod_{i=1}^{n}X_i,\boxtimes_{i=1}^{n}\cC_i)\to(Y,\cC_Y)$.  This distinction is
essential: unary WCP equals CP, as shown in
Lemma~\ref{lem:unary-cr}.
\end{remark}

We shall repeatedly use the following unary remotehood criterion.

\begin{lemma}\label{lem:unary-cr}
A map $g:(X,\cC_X)\to(Y,\cC_Y)$ is CP if and only if, for every
$x\in X$ and $D\in\cR_{g(x)}$, there is $C\in\cR_x$ such that
$g(C^c)\subseteq D^c$.  Thus WCP and CP coincide for unary maps.
\end{lemma}

\begin{proof}
If $g$ is CP, take $C=g^{-1}(D)$.  Then $C\in\cR_x$ and
$g(C^c)\subseteq D^c$.

Conversely, assume the remotehood condition and let $D\in\cC_Y$.  Put
$E=g^{-1}(D)$.  If $E=X$, there is nothing to prove.  For each
$x\in X\setminus E$, choose $C_x\in\cR_x$ with
$g(C_x^c)\subseteq D^c$.  If $y\in E\setminus C_x$, then
$g(y)\in D\cap D^c$, which is impossible.  Hence $E\subseteq C_x$, while
$x\notin C_x$.  It follows that
\[
  E=\bigcap_{x\in X\setminus E}C_x\in\cC_X.
\]
Thus $g^{-1}(D)$ is convex and $g$ is CP.

Finally, when $n=1$, the product in \eqref{eq:wcp} is naturally
identified with $C^c$.  Hence Definition~\ref{def:wcp} is exactly the
remotehood condition proved equivalent to CP above.  Therefore unary
WCP and CP coincide.
\end{proof}

For a real vector space $E$, let
\[
  \Conv(E) =\{C\subseteq E:
  tx+(1-t)y\in C\text{ for all }x,y\in C, t\in[0,1]\}
\]
denote its usual linear convexity; see, for example,~\cite{Zalinescu2002}.
No topological closure is involved.  We use the notation
\[
  \cD_X=2^X,
  \qquad
  \cT_X=\{\varnothing,X\},
  \qquad
  \cI=\Conv(\mathbb R),
\]
for the discrete, trivial, and ordinary interval convexities,
respectively.

\section{Discrete-scalar compatibility and basic WCP tools}
\label{sec:discrete-scalar}

\subsection{The discrete-scalar model}

For vector addition, the distinction between factorwise WCP and unary WCP
on the rectangular product is essential: the latter condition forces the
vector convexity to be trivial.  The following is the additive specialization
of the joint-CP obstruction used in the convex-ring setting
of~\cite{AnShi2026}; a short proof is included for clarity.

\begin{proposition}\label{prop:joint-cp}
Let $V$ be a real vector space equipped with a convexity $\cC_V$.  The
addition map
\[
  +:(V\times V,\cC_V\boxtimes\cC_V)\longrightarrow(V,\cC_V)
\]
is CP if and only if $\cC_V=\{\varnothing,V\}$.
\end{proposition}

\begin{proof}
The trivial convexity works.  Conversely, suppose addition is CP and let
$\varnothing\neq C\in\cC_V$.  Write $+^{-1}(C)=A\times B$.  Fix $c\in C$.
For every $x\in V$, $(x,c-x)\in+^{-1}(C)$, so $A=V$; similarly $B=V$.
Thus $+^{-1}(C)=V\times V$.  Since addition is surjective, it follows that
$C=V$.
\end{proof}

The discrete real field $\Rd=(\mathbb R,\cD_{\mathbb R})$ is a convex field
in the sense of~\cite{AnShi2026}.  Indeed, if
$f:\mathbb R^n\to\mathbb R$ and $x=(x_1,\ldots,x_n)$, then the scalar CRs
$C_i=\mathbb R\setminus\{x_i\}$ satisfy
$\prod_iC_i^c=\{x\}$.  They therefore witness factorwise WCP of every
$n$-ary operation on $\mathbb R$.  Unary maps between discretely convex sets
are CP as well, so in particular additive and multiplicative inversion have
the required properties.

This rigidity explains why the following definition uses factorwise WCP
rather than joint CP with respect to the rectangular product convexity.  We
now equip the scalar field with the discrete convexity
$\Rd=(\mathbb R,\cD_{\mathbb R})$ and specialize the convex-module framework
of~\cite{AnShi2026} to real vector spaces over $\Rd$.  To avoid confusion
with barycentric convex spaces and locally convex topological vector spaces,
we use the qualified term \emph{discrete-scalar abstract convex real vector
space}.

\begin{definition}
\label{def:CVs}
Let $V$ be a real vector space and $\cC_V$ a convexity on $V$.  The pair
$(V,\cC_V)$ is a
\emph{discrete-scalar abstract convex real vector space}, abbreviated
in this paper to \emph{CV space},
if:
\begin{enumerate}
  \item[(DV1)] addition $+:V\times V\to V$ is factorwise WCP for the two
  copies of $(V,\cC_V)$;
  \item[(DV2)] $x\mapsto-x$ is CP;
  \item[(DV3)] scalar multiplication
  \[
    \mu:(\mathbb R,\cD_{\mathbb R})\times(V,\cC_V)
       \longrightarrow(V,\cC_V),
    \qquad \mu(\lambda,x)=\lambda x,
  \]
  is factorwise WCP.
\end{enumerate}
\end{definition}

Condition \emph{(DV2)} is retained to state explicitly the usual
requirement that additive inversion be CP in the convex-module terminology.  It
will follow from \emph{(DV3)} in Proposition~\ref{prop:fixed-scalar}; hence
it is not an independent axiom in the present discrete-scalar setting.

The following obstruction shows that ordinary interval convexity on the
scalar field is incompatible with the analogous factorwise-WCP requirement
for the scalar action on an ordinarily convex vector space.

\begin{theorem}
\label{thm:standard-scalar-obstruction}
Let $V\neq\{0\}$ be a real vector space.  Then
\[
  \mu:(\mathbb R,\cI)\times(V,\Conv(V))\longrightarrow(V,\Conv(V)),
  \qquad \mu(r,v)=rv,
\]
is not factorwise WCP.
\end{theorem}

\begin{proof}
Assume, to the contrary, that $\mu$ is factorwise WCP.  Fix
$e\in V\setminus\{0\}$ and consider the input $(1,e)$.  The singleton
$D=\{2e\}$ is ordinarily convex and avoids $\mu(1,e)=e$; hence
$D\in\cR_{\mu(1,e)}$.  Definition~\ref{def:wcp} therefore gives an interval
$A\in\cR_1$ and an ordinarily convex set $B\in\cR_e$ such that
\begin{equation}\label{eq:scalar-witness}
  \mu(A^c\times B^c)\subseteq V\setminus\{2e\}.
\end{equation}
Since $e\in B^c$ and $2e=2\cdot e$, inclusion
\eqref{eq:scalar-witness} forces $2\in A$.  Since $1\in A^c$ and
$2e=1\cdot(2e)$, it also forces $2e\in B$.
Set $\theta=1/(2+\sqrt2)\in(0,1)$.  Then
\[
  1=\theta(-\sqrt2)+(1-\theta)2,
  \qquad
  e=\theta(-\sqrt2e)+(1-\theta)2e.
\]
If $-\sqrt2\in A$, interval convexity together with $2\in A$ would imply
$1\in A$, a contradiction.  Hence $-\sqrt2\in A^c$.  Similarly, if
$-\sqrt2e\in B$, ordinary convexity together with $2e\in B$ would imply
$e\in B$.  Thus $-\sqrt2e\in B^c$.  But
\[
  \mu(-\sqrt2,-\sqrt2e)=2e,
\]
contradicting \eqref{eq:scalar-witness}.
\end{proof}

For completeness, we use the terminology of~\cite{AnShi2026} as follows.
A convex ring is a ring whose addition and multiplication are factorwise
WCP and whose additive inversion is CP.  A convex-module pair consists of
such a convex ring and a module whose addition and scalar action are
factorwise WCP and whose additive inversion is CP.  With this terminology,
the failure of the standard real scalar structure is immediate.

\begin{corollary}
\label{cor:standard-real-not-ring}
The real field with ordinary interval convexity is not a convex ring in the
factorwise WCP sense.  Consequently, for nonzero $V$, the standard-standard
pair $((\mathbb R,\cI),(V,\Conv(V)))$ is not a convex-module pair.
\end{corollary}

\begin{proof}
Apply Theorem~\ref{thm:standard-scalar-obstruction} with $V=\mathbb R$.
It shows that ordinary real multiplication is not WCP.  The second assertion
also follows directly from the same theorem.
\end{proof}

The preceding obstruction motivates the following observation concerning
the role of discrete scalar convexity in the present framework.

\begin{remark}
The choice of scalar convexity in Definition~\ref{def:CVs} is substantive
rather than merely notational.
When the scalar field carries the discrete convexity, the set
$\mathbb R\setminus\{\lambda\}$ is a scalar CR of $\lambda$ whose
complement is the singleton $\{\lambda\}$. Consequently, factorwise WCP
of scalar multiplication reduces precisely to convexity preservation of
the fixed-scalar maps
\[
  h_\lambda:V\longrightarrow V,
  \qquad h_\lambda(x)=\lambda x;
\]
see Proposition~\ref{prop:fixed-scalar}. In particular, these maps are CP
for the ordinary convexity $\Conv(V)$, and together with WCP of ordinary
vector addition this yields Corollary~\ref{cor:ordinary-discrete}.

Thus $\Rd$ provides a natural sufficient scalar convexity for the theory
developed below. No uniqueness or necessity of the discrete scalar
convexity is claimed.
\end{remark}

For the scalar axiom, discreteness yields the following useful fixed-scalar criterion.

\begin{proposition}\label{prop:fixed-scalar}
Let $V$ be a real vector space equipped with a convexity $\cC_V$.  Then
condition \emph{(DV3)} is equivalent to
\begin{equation}\label{eq:fixed-scalar}
  h_\lambda:V\to V,\qquad h_\lambda(x)=\lambda x,
  \quad\text{being CP for every }\lambda\in\mathbb R.
\end{equation}
\end{proposition}

\begin{proof}
Assume \emph{(DV3)}.  Fix $\lambda\in\mathbb R$, $x\in V$, and
$D\in\cR_{\lambda x}$.  Factorwise WCP gives a scalar CR $A$ of
$\lambda$ and a CR $B$ of $x$ such that
$\mu(A^c\times B^c)\subseteq D^c$.  Since $\lambda\in A^c$, we have
$h_\lambda(B^c)\subseteq D^c$.  Lemma~\ref{lem:unary-cr} shows that
$h_\lambda$ is CP.

Conversely, suppose that all $h_\lambda$ are CP.  Given
$(\lambda,x)\in\mathbb R\times V$ and $D\in\cR_{\lambda x}$, the unary
criterion supplies $B\in\cR_x$ such that
$h_\lambda(B^c)\subseteq D^c$.  Since the scalar convexity is discrete,
$A=\mathbb R\setminus\{\lambda\}$ is a scalar CR of $\lambda$ and
$A^c=\{\lambda\}$.  Hence
$\mu(A^c\times B^c)\subseteq D^c$, proving \emph{(DV3)}.
\end{proof}

\begin{remark}\label{rem:redundancy}
As noted after Definition~\ref{def:CVs}, condition \emph{(DV2)} is
redundant, since it is the case $\lambda=-1$ of
Proposition~\ref{prop:fixed-scalar}.  By contrast, for fixed $x\in V$ the
orbit map $\lambda\mapsto\lambda x$ from $\Rd$ is automatically CP for
every target convexity, because all subsets of $\mathbb R$ are convex.
Thus CP of the orbit maps does not characterize \emph{(DV3)}.
Consequently, a CV space is precisely a real vector space carrying a
convex-module structure over $\Rd$ in the terminology of~\cite{AnShi2026}.
\end{remark}

The trivial and discrete convexities give the following examples.

\begin{proposition}\label{prop:extremes}
Every real vector space becomes a CV space under either the trivial
convexity $\cT_V$ or the discrete convexity $\cD_V$.
\end{proposition}

\begin{proof}
For the trivial convexity, the only target CR of any point is
$\varnothing$.  Taking both source CRs to be $\varnothing$ proves that
addition is WCP.  Every self-map of $(V,\cT_V)$ is CP;
in particular, negation and all fixed-scalar maps $h_\lambda$ are CP.
Proposition~\ref{prop:fixed-scalar} therefore gives \emph{(DV3)}.

For the discrete convexity, suppose that $x+y\notin D$.  Take
\[
  P=V\setminus\{x\},\qquad Q=V\setminus\{y\}.
\]
Then $P\in\cR_x$, $Q\in\cR_y$, and
$
  P^c+Q^c=\{x+y\}\subseteq D^c,
$
so addition is WCP.  Every self-map of $(V,\cD_V)$ is CP, because the
inverse image of every subset of $V$ again belongs to $\cD_V$.  Thus
negation and every $h_\lambda$ are CP, and
Proposition~\ref{prop:fixed-scalar} again yields \emph{(DV3)}.
\end{proof}

\subsection{Ordinary vector convexity}

We next verify that the most familiar vector convexity satisfies the
discrete-scalar axioms.

Maximal convex sets avoiding a prescribed point are classically called
semispaces; see Hammer~\cite{Hammer1955}.  We record the elementary property
needed for addition.

\begin{lemma}\label{lem:maximal-convex}
Let $V$ be a real vector space and let $C\in\Conv(V)$ with $0\notin C$.
There is a maximal member
$S\in\Conv(V)$ such that $C\subseteq S$ and $0\notin S$.  For every such
$S$, its complement $K=V\setminus S$ satisfies
\begin{equation}\label{eq:k-plus-k}
  K+K\subseteq K.
\end{equation}
\end{lemma}

\begin{proof}
The union of a chain of ordinarily convex sets avoiding $0$ is ordinarily
convex and still avoids $0$, so the first assertion follows from Zorn's
lemma.  Let $a,b\in K$ and suppose, to the contrary, that $c=a+b\in S$.
If $a=0$, then $b=c\in S$, and similarly if $b=0$; hence $a,b\neq0$.

Since $a\notin S$, the ordinary convex hull of $S\cup\{a\}$ strictly
contains $S$.  If it avoided $0$, it would be a convex set containing $C$
and strictly larger than $S$, contrary to the maximality of $S$.  Hence
$0$ belongs to this hull.  In a convex combination representing $0$, the
total coefficient of the terms belonging to $S$ cannot be zero, since
otherwise the representation would give $0=a$, contrary to $a\neq0$.
Those terms may therefore be normalized and combined into a single point
of $S$.  Thus there are $s\in S$ and $t\in[0,1]$ such that
\[
  0=ta+(1-t)s.
\]
Here $t\neq0$, since $0\notin S$, and $t\neq1$, since $a\neq0$.
Consequently, $t\in(0,1)$ and $a=-\alpha s$ for
$\alpha=(1-t)/t>0$.  Applying the same argument to $b$ gives
$b=-\beta u$ for some $u\in S$ and $\beta>0$.
Consequently,
\[
  0=\frac{1}{1+\alpha+\beta}c
    +\frac{\alpha}{1+\alpha+\beta}s
    +\frac{\beta}{1+\alpha+\beta}u
\]
is a convex combination of points of $S$, contradicting $0\notin S$.
Therefore $a+b\notin S$, which proves \eqref{eq:k-plus-k}.
\end{proof}

The separator lemma yields WCP of ordinary vector addition.

\begin{theorem}
\label{thm:ordinary-addition}
For every real vector space $V$, addition
\[
  +:(V,\Conv(V))\times(V,\Conv(V))\longrightarrow(V,\Conv(V))
\]
is factorwise WCP.
\end{theorem}

\begin{proof}
The assertion is immediate for the zero space.  Let $x,y\in V$, put
$z=x+y$, and take $D\in\Conv(V)$ with $z\notin D$.  Apply
Lemma~\ref{lem:maximal-convex} to $C=D-z$ and let $S$ be the resulting
maximal convex set.  Put $K=V\setminus S$ and define
\[
  M=x+S,\qquad N=y+S.
\]
Translations preserve ordinary convexity, and $0\notin S$, so $M$ and $N$
are CRs of $x$ and $y$.  Moreover,
\[
  M^c+N^c=(x+K)+(y+K)
  \subseteq z+K
  \subseteq D^c.
\]
The last inclusion follows from $D-z\subseteq S$.  Thus $M,N$ are the
required factorwise WCP witnesses.
\end{proof}

Combining this result with the fixed-scalar criterion gives ordinary
convexity with discrete scalars.

\begin{corollary}
\label{cor:ordinary-discrete}
For every real vector space $V$, $(V,\Conv(V))$ is a CV space.  Equivalently,
ordinary vector convexity makes $V$ a convex module over the discrete convex
field $\Rd$.
\end{corollary}

\begin{proof}
Intersections and inclusion-directed unions of ordinarily convex sets are
ordinarily convex, so $\Conv(V)$ is an abstract convexity.
Theorem~\ref{thm:ordinary-addition} proves \emph{(DV1)}.  For every
$\lambda\in\mathbb R$, the inverse image of an ordinarily convex set under
$h_\lambda$ is ordinarily convex.  Proposition~\ref{prop:fixed-scalar}
therefore proves \emph{(DV3)}, and \emph{(DV2)} follows from
Remark~\ref{rem:redundancy}.
\end{proof}

\begin{remark}
An abstractly convex set need not be ordinarily convex.  In the discrete
convexity on $\mathbb R$, the set $\{0,1\}$ is convex and
$\co(\{0,1\})=\{0,1\}$, so $1/2$ need not belong to an abstract convex
hull.
\end{remark}

\subsection{General tools for factorwise WCP maps}

We record several general properties of factorwise WCP maps.
Although independent of the vector-space structure, they will be used
repeatedly in the sequel.  We begin with slices.

\begin{proposition}\label{prop:slices}
Every one-variable slice of a WCP map is CP.
\end{proposition}

\begin{proof}
Fix all variables except the $j$-th.  In \eqref{eq:wcp}, every fixed
coordinate belongs to the complement of its CR.  Hence the $j$-th slice
maps $C_j^c$ into the complement of the target CR, and
Lemma~\ref{lem:unary-cr} applies.
\end{proof}

The next result records stability under coordinatewise CP precomposition.

\begin{proposition}
\label{prop:precomposition}
Let $n\geq1$.  If $f:\prod_{i=1}^{n}Y_i\to Z$ is WCP and each
$g_i:X_i\to Y_i$ is CP, $1\leq i\leq n$, then
$(x_i)_i\mapsto f\bigl((g_i(x_i))_i\bigr)$ is WCP.
\end{proposition}

\begin{proof}
First choose WCP witnesses $B_i$ at $g_i(x_i)$.  By
Lemma~\ref{lem:unary-cr}, choose $A_i\in\cR_{x_i}$ with
$g_i(A_i^c)\subseteq B_i^c$.  These $A_i$ satisfy \eqref{eq:wcp} for the
composite.
\end{proof}

A corresponding block-substitution rule follows.

\begin{proposition}\label{prop:block-substitution}
Let $m\geq1$, and let $f:\prod_{j=1}^mY_j\to Z$ be WCP.  For each
$j\in\{1,\ldots,m\}$, let $I_j$ be a nonempty finite index set and let
\[
  g_j:\prod_{i\in I_j}X_i\longrightarrow Y_j
\]
be WCP.  Assume that $I_1,\ldots,I_m$ are pairwise disjoint.  Then
\[
  (x_i)_{i\in\bigcup_{j=1}^m I_j}
  \longmapsto
  f\bigl((g_j((x_i)_{i\in I_j}))_{j=1}^m\bigr)
\]
is WCP.
\end{proposition}

\begin{proof}
At a fixed input and for a target CR, first choose factorwise WCP witnesses
$B_j$ for $f$.  For each target CR $B_j$ of $g_j$ at its input block,
choose factorwise witnesses $A_i$ for $g_j$.  The image under each $g_j$ of
the corresponding product of the $A_i^c$ lies in $B_j^c$, and the image of
the resulting product under $f$ lies in the complement of the original
target CR.
\end{proof}

Finally, the remotehood formulation yields the following hull principle.

\begin{theorem}\label{thm:wcp-hull}
Let $n\geq1$.  If $f:\prod_{i=1}^{n}X_i\to Y$ is WCP, then for arbitrary
$A_i\subseteq X_i$, $1\leq i\leq n$,
\begin{equation}\label{eq:wcp-hull}
  f\left(\prod_{i=1}^{n}\co_{X_i}(A_i)\right)
  \subseteq
  \co_Y\left(f\left(\prod_{i=1}^{n}A_i\right)\right).
\end{equation}
\end{theorem}

\begin{proof}
If some $A_i$ is empty, then $\co(A_i)=\varnothing$ and the assertion is
immediate.  Assume that all $A_i$ are nonempty.
Let $x_i\in\co(A_i)$, and suppose $f(x_1,\ldots,x_n)$ does not belong
to the right-hand side $H$.  WCP gives $C_i\in\cR_{x_i}$ with
$f(\prod_{i=1}^{n}C_i^c)\subseteq H^c$.  Since
$x_i\in\co(A_i)$ and
$x_i\notin C_i$, one has $A_i\nsubseteq C_i$.  Choose
$a_i\in A_i\cap C_i^c$.  Then $f(a_1,\ldots,a_n)\in H\cap H^c$, a
contradiction.
\end{proof}

\section{Affine structure, subspaces, and products}
\label{sec:affine}

\subsection{Affine maps and hull calculus}

Translations and fixed-scalar maps already arise in the general
convex-module framework of~\cite{AnShi2026}.  We record their specialization
here because it supplies the affine invariance used in the hull calculus.

\begin{theorem}\label{thm:affine-maps}
Let $(V,\cC_V)$ be a CV space.  Every translation
$\tau_a(x)=a+x$ is a convex isomorphism.  Every
homothety $h_\lambda(x)=\lambda x$ is CP, and it is a convex isomorphism
when $\lambda\neq0$.  Consequently, $x\mapsto a+\lambda x$ is CP and is
a convex isomorphism whenever $\lambda\neq0$.
\end{theorem}

\begin{proof}
Translations are CP by Proposition~\ref{prop:slices}, and
$\tau_a^{-1}=\tau_{-a}$ is CP.  The assertions about homotheties follow
from \eqref{eq:fixed-scalar}, with inverse $h_{1/\lambda}$ when
$\lambda\neq0$.  Compose these maps.
\end{proof}

Translation and nonzero-homothety invariance immediately yield the following
transport formulas.

\begin{corollary}\label{cor:transport}
Let $(V,\cC_V)$ be a CV space.  For $A\subseteq V$, $a,x\in V$, and
$\lambda\neq0$,
\begin{align}
  \co(a+\lambda A)&=a+\lambda\co(A),\label{eq:affine-hull}\\
  \cR_{a+\lambda x}&=\{a+\lambda C:C\in\cR_x\}.
\end{align}
In particular, $C$ is convex if and only if $a+\lambda C$ is convex.
\end{corollary}

\begin{proof}
Put $g(z)=a+\lambda z$.  By Theorem~\ref{thm:affine-maps}, $g$ is a
convex isomorphism.  Applying Theorem~\ref{thm:wcp-hull} to the unary CP
map $g$ gives
$
  g(\co(A))\subseteq\co(g(A)).
$
Applying the same result to $g^{-1}$, with $g(A)$ in place of $A$, gives
the reverse inclusion.  Thus \eqref{eq:affine-hull} holds.  Moreover,
$C\in\cR_x$ implies $g(C)\in\cR_{g(x)}$, while
$D\in\cR_{g(x)}$ implies $g^{-1}(D)\in\cR_x$ and
$D=g(g^{-1}(D))$.  This proves the CR formula.
\end{proof}

The condition $\lambda\neq0$ is essential.  If a nonzero $V$ has the
trivial convexity and $A\neq\varnothing$, then
$h_0(\co(A))=\{0\}$ whereas
$\co(h_0(A))=\co(\{0\})=V$.

For an integer $n\geq1$, subsets $A_i\subseteq V$, and scalars
$\lambda_i\in\mathbb R$, write
\[
  \sum_{i=1}^{n}\lambda_iA_i
  =\left\{\sum_{i=1}^{n}\lambda_i a_i:
  a_i\in A_i,\ 1\leq i\leq n\right\}.
\]

We next pass from addition to finite linear combinations.

\begin{proposition}\label{prop:linear-combinations}
Let $(V,\cC_V)$ be a CV space, let $n\geq1$, and fix
$\lambda_1,\ldots,\lambda_n\in\mathbb R$.  Then
\[
  L:V^n\longrightarrow V,\qquad
  L(x_1,\ldots,x_n)=\sum_{i=1}^{n}\lambda_ix_i,
\]
is factorwise WCP.
\end{proposition}

\begin{proof}
Let $s_1(x_1)=x_1$ and
$s_n(x_1,\ldots,x_n)=s_{n-1}(x_1,\ldots,x_{n-1})+x_n$.
The identity is CP and addition is WCP; hence
Proposition~\ref{prop:block-substitution} proves inductively that every
$s_n$ is WCP.  Precompose its coordinates with the CP maps
$h_{\lambda_i}$ and apply Proposition~\ref{prop:precomposition}.
\end{proof}

Applying the hull principle gives the Minkowski hull calculus.

\begin{theorem}\label{thm:minkowski}
Let $(V,\cC_V)$ be a CV space.  Let $n\geq1$, let
$A_1,\ldots,A_n\subseteq V$, and fix
$\lambda_1,\ldots,\lambda_n\in\mathbb R$.  Then
\begin{align}
  \sum_{i=1}^{n}\lambda_i\co(A_i)
  &\subseteq\co\left(\sum_{i=1}^{n}\lambda_iA_i\right),
  \label{eq:linear-hull-inclusion}\\
  \co\left(\sum_{i=1}^{n}\lambda_iA_i\right)
  &=\co\left(\sum_{i=1}^{n}\lambda_i\co(A_i)\right).
  \label{eq:linear-hull-equality}
\end{align}
In particular,
\begin{align*}
  \co(A)+\co(B)&\subseteq\co(A+B),&
  \co(A)-\co(B)&\subseteq\co(A-B),\\
  \co(A+B)&=\co(\co(A)+\co(B)),&
  \co(A-B)&=\co(\co(A)-\co(B)).
\end{align*}

\end{theorem}

\begin{proof}
Set
\[
  S=\sum_{i=1}^{n}\lambda_iA_i,
  \qquad
  T=\sum_{i=1}^{n}\lambda_i\co(A_i).
\]
Theorem~\ref{thm:wcp-hull}, applied to
Proposition~\ref{prop:linear-combinations}, gives $T\subseteq\co(S)$,
which is \eqref{eq:linear-hull-inclusion}.  Since
$A_i\subseteq\co(A_i)$ for every $i$, we also have $S\subseteq T$, and
therefore $\co(S)\subseteq\co(T)$.  Conversely, taking convex hulls in
$T\subseteq\co(S)$ gives
\[
  \co(T)\subseteq\co(\co(S))=\co(S).
\]
Thus $\co(S)=\co(T)$.
\end{proof}

\begin{remark}
The WCP hull principle yields the preceding identities without assuming
that the intermediate sets appearing before the outer hulls are convex.
In particular, the definition of a CV space does not include closure of
$\cC_V$ under Minkowski sums, nor does CP require the direct image of a
convex set to be convex.  Thus the outer hulls record the conclusion
available under the stated hypotheses alone.  In the reachable-set setting
below, an explicit example shows that failure of convexity of a CP direct
image can make the final outer hull indispensable.
\end{remark}

For a map $T:X\to Y$ and a subset $A\subseteq X$, we write
\[
  TA=T(A)=\{T(a):a\in A\}.
\]

The CP assumptions used in the reachable-set formula admit the following
intrinsic characterization.

\begin{proposition}\label{prop:one-step-rollout}
Let $(V,\cC_V)$ and $(U,\cC_U)$ be CV spaces, and let
$F:V\to V$ and $G:U\to V$ be linear maps.  Then the one-step rollout map
\[
  \Phi_1:V\times U\longrightarrow V,
  \qquad
  \Phi_1(x,u)=Fx+Gu,
\]
is factorwise WCP if and only if both $F$ and $G$ are CP.
\end{proposition}

\begin{proof}
If $F$ and $G$ are CP, then
Proposition~\ref{prop:precomposition}, applied to the WCP addition map,
shows that $(x,u)\mapsto Fx+Gu$ is factorwise WCP.  Conversely, if
$\Phi_1$ is factorwise WCP, Proposition~\ref{prop:slices} shows that its
slices are CP.  Since $\Phi_1(x,0)=Fx$ and $\Phi_1(0,u)=Gu$, both $F$ and
$G$ are CP.
\end{proof}

\subsection{Reachable-set hulls}

The preceding rollout criterion and hull calculus yield exact
convex-hull propagation formulas for uncertain linear systems.
\begin{example}
\label{ex:uncertain-linear-system}
Let $(V,\cC_V)$ and $(U,\cC_U)$ be CV spaces, and let
$F:V\to V$ and $G:U\to V$ be linear maps that are CP.
By Proposition~\ref{prop:one-step-rollout}, these assumptions are
equivalent to factorwise WCP of the one-step rollout map.  Consider
\begin{equation}\label{eq:uncertain-system}
  x_{k+1}=Fx_k+Gu_k,
\end{equation}
where $x_0\in X_0\subseteq V$ and $u_j\in U_j\subseteq U$.  For $k\geq1$,
the standard $k$-step (exact-time) reachable set~\cite{BlanchiniMiani2015}
is
\begin{equation}\label{eq:reachable-set}
  \mathsf{Reach}_k
  =F^kX_0+\sum_{j=0}^{k-1}F^{k-1-j}GU_j.
\end{equation}
Every power of $F$ and every composite $F^{k-1-j}G$ is CP, because
CP maps are closed under composition.  Proposition~\ref{prop:linear-combinations},
followed by coordinatewise CP precomposition, therefore shows that the rollout map
\[
  \Phi_k(x_0,u_0,\ldots,u_{k-1})
  =F^kx_0+\sum_{j=0}^{k-1}F^{k-1-j}Gu_j
\]
is factorwise WCP.  Put
\[
  S_k=F^kX_0+\sum_{j=0}^{k-1}F^{k-1-j}GU_j,
  \qquad
  T_k=F^k\co_V(X_0)
       +\sum_{j=0}^{k-1}F^{k-1-j}G\co_U(U_j).
\]
Then $S_k=\mathsf{Reach}_k$.  The inclusions
$X_0\subseteq\co_V(X_0)$ and $U_j\subseteq\co_U(U_j)$ give
$S_k\subseteq T_k$, and hence $\co_V(S_k)\subseteq\co_V(T_k)$.
On the other hand, Theorem~\ref{thm:wcp-hull}, applied to $\Phi_k$, gives
$T_k\subseteq\co_V(S_k)$, so
$\co_V(T_k)\subseteq\co_V(S_k)$.  Therefore
\begin{equation}\label{eq:reachable-hull}
  \co_V(\mathsf{Reach}_k)
  =\co_V\!\left(
    F^k\co_V(X_0)
    +\sum_{j=0}^{k-1}F^{k-1-j}G\co_U(U_j)
  \right).
\end{equation}
Equivalently, with $\mathsf{Reach}_0=X_0$, for every $k\geq0$,
\begin{equation}\label{eq:reachable-recursion}
  \co_V(\mathsf{Reach}_{k+1})
  =\co_V\!\left(
    F\co_V(\mathsf{Reach}_k)+G\co_U(U_k)
  \right).
\end{equation}
The CP assumptions do not follow merely from linearity: the CV axioms make
every homothety CP, but they do not make an arbitrary linear operator CP.
When $V$ and $U$ carry their ordinary convexities, every linear map is CP and
the expression inside the outer hull in \eqref{eq:reachable-hull} is already
convex.  The outer hull can then be omitted, as in the standard reachable-set
calculus.  For general CV spaces it is indispensable, as the following
one-step example shows.

Let $U=\mathbb R^2$ carry the discrete convexity and let $V=\mathbb R$
carry ordinary interval convexity.  Define
\[
  F:V\to V,\quad F(x)=0,
  \qquad
  G:U\to V,\quad G(s,t)=s.
\]
The map $F$ is CP, and $G$ is CP because its domain is discretely convex.
Take
\[
  X_0=\{0\},\qquad U_0=\{(0,0),(1,0)\}.
\]
Since $U$ is discretely convex, $\co_U(U_0)=U_0$.  Hence
\[
  \mathsf{Reach}_1=FX_0+GU_0=\{0,1\},
  \qquad
  \co_V(\mathsf{Reach}_1)=[0,1],
\]
whereas
\[
  F\co_V(X_0)+G\co_U(U_0)=\{0,1\}
\]
is not convex in $V$.  Therefore the outer hull in
\eqref{eq:reachable-hull} cannot in general be removed.
\end{example}

\subsection{Subspaces and finite products}

We first determine the hulls of algebraic subspaces.

\begin{theorem}\label{thm:subspace-hulls}
Let $(V,\cC_V)$ be a CV space.
\begin{enumerate}
  \item For every additive subgroup $H\leq(V,+)$, the hull $\co(H)$ is an
  additive subgroup of $V$.
  \item For every real linear subspace $W\leq_{\mathbb R}V$, the hull
  $\co(W)$ is a real linear subspace of $V$.
  \item For every $A\subseteq V$,
  $\co(\operatorname{span}_{\mathbb R}A)$ is the smallest convex real
  linear subspace of $V$ containing $A$.
  \item For every real linear subspace $W\leq_{\mathbb R}V$ and every
  $a\in V$,
  \[
    \co(a+W)=a+\co(W).
  \]
  In particular, the convex hull of an affine subspace is an affine
  subspace.
\end{enumerate}
\end{theorem}

\begin{proof}
Since $H-H=H$, Theorem~\ref{thm:minkowski} gives
\[
  \co(H)-\co(H)\subseteq\co(H-H)=\co(H),
\]
and $0\in H\subseteq\co(H)$.  Thus $\co(H)$ is nonempty and closed
under subtraction, so it is an additive subgroup.  This proves the first
assertion.  Applying it to the additive group underlying a real linear
subspace $W$ shows that $\co(W)$ is an additive subgroup.  Moreover, for
every $\lambda\in\mathbb R$,
\[
  \lambda\co(W)\subseteq\co(\lambda W)\subseteq\co(W),
\]
where the first inclusion is the one-variable case of
Theorem~\ref{thm:minkowski} and the second follows from $\lambda W\subseteq
W$.  Hence $\co(W)$ is also closed under real scalar multiplication and is
a real linear subspace.

For $A\subseteq V$, the preceding part shows that
$\co(\operatorname{span}_{\mathbb R}A)$ is a convex real linear subspace
containing $A$.  If $L$ is any convex real linear subspace containing $A$,
then $\operatorname{span}_{\mathbb R}A\subseteq L$, and convexity of $L$
gives $\co(\operatorname{span}_{\mathbb R}A)\subseteq L$.  This proves
minimality.  Finally, Corollary~\ref{cor:transport}, with $\lambda=1$,
gives $\co(a+W)=a+\co(W)$, which is an affine subspace.
\end{proof}

We next show that the construction is inherited by induced subspaces.

\begin{theorem}\label{thm:induced-subspace}
Let $(V,\cC_V)$ be a CV space.  If $W$ is a real linear subspace of $V$,
then
\[
  \cC_V|_W=\{C\cap W:C\in\cC_V\}
\]
makes $W$ a CV space.  For every
$A\subseteq W$,
\begin{equation}\label{eq:trace-hull}
  \co_W(A)=W\cap\co_V(A).
\end{equation}
If $W\in\cC_V$, then $\co_W(A)=\co_V(A)$.
\end{theorem}

\begin{proof}
Arbitrary intersections and the two constant members are inherited
immediately by the trace family.  It remains to verify directed unions.
The assertion is immediate for the empty family, so let
$\{A_i:i\in I\}$ be a nonempty inclusion-directed family in
$\cC_V|_W$.  For each $i$, choose $C_i\in\cC_V$ such that
$A_i=C_i\cap W$, and put $H_i=\co_V(A_i)$.  Since
$A_i\subseteq H_i\cap W$, while $H_i\subseteq C_i$, we obtain
$H_i\cap W=A_i$.  If $A_i\cup A_j\subseteq A_k$, then
$H_i\cup H_j\subseteq H_k$, so the $H_i$ form an inclusion-directed
family.  Hence $\bigcup_iH_i\in\cC_V$, and
\[
  \bigcup_iA_i=\left(\bigcup_iH_i\right)\cap W
\]
is trace-convex.

Suppose $x,y\in W$ and $D=C\cap W$ avoids $x+y$.  Since $W$ is a
linear subspace, $x+y\in W$; hence
\[
  x+y\notin C\cap W\quad\Longrightarrow\quad x+y\notin C.
\]
Thus $C\in\cR_{x+y}$ in the ambient space.  Ambient WCP supplies
$M\in\cR_x$ and $N\in\cR_y$ such that $M^c+N^c\subseteq C^c$.
The sets $M\cap W$ and $N\cap W$ are trace CRs of $x$ and $y$, and their
complements relative to $W$ satisfy
\begin{align*}
 &(W\setminus(M\cap W))+(W\setminus(N\cap W))\\
 &\qquad=(W\cap M^c)+(W\cap N^c)
 \subseteq W\cap C^c=W\setminus D.
\end{align*}
Hence addition is factorwise WCP.  Every fixed homothety restricts to a CP map because
$
  (h_\lambda|_W)^{-1}(C\cap W)=W\cap h_\lambda^{-1}(C).
$
The fixed-scalar criterion gives the scalar-multiplication axiom, and the
case $\lambda=-1$ gives the negation axiom.  Finally, for $A\subseteq W$,
the condition $A\subseteq C\cap W$ is equivalent to
$A\subseteq C$.  Therefore
\begin{align*}
  \co_W(A)
  &=\bigcap\{C\cap W:C\in\cC_V,\ A\subseteq C\cap W\}\\
  &=W\cap\bigcap\{C\in\cC_V:A\subseteq C\}\\
  &=W\cap\co_V(A),
\end{align*}
which proves \eqref{eq:trace-hull}.  If $W\in\cC_V$, then minimality of
the ambient hull gives $\co_V(A)\subseteq W$, and consequently
$\co_W(A)=\co_V(A)$.
\end{proof}

\begin{remark}
The trace convexity has the expected initial property.  If
$\iota:W\hookrightarrow V$ is the inclusion and $(X,\cC_X)$ is an abstract
convex space, then a map $f:X\to W$ is CP for the trace convexity if and
only if $\iota\circ f:X\to V$ is CP.
\end{remark}

\begin{remark}
The intersection in \eqref{eq:trace-hull} is necessary.  Under the trivial
convexity, for a proper nonempty subspace $W$ and
$\varnothing\neq A\subseteq W$, one has $\co_V(A)=V$ but $\co_W(A)=W$.
\end{remark}

The preceding inheritance theorem should not be confused with declaring
the linear subspaces themselves to be the convex sets.  The latter choice
fails in every nonzero vector space.

For a real vector space $V$, let
\[
  \cS(V)=\{\varnothing\}\cup\{W:W\leq_{\mathbb R}V\}.
\]
The empty intersection is $V$.  An intersection containing the member
$\varnothing$ is empty; otherwise it is an intersection of linear subspaces
and hence a linear subspace.  For a directed family in $\cS(V)$, if all members are empty, its
union is empty.  Otherwise discard the empty member.  If
$\{W_i:i\in I\}$ is the resulting nonempty inclusion-directed family of
linear subspaces and $x,y\in\bigcup_iW_i$, directedness places $x$ and $y$
in a common member $W_k$.  Hence $x+y\in W_k$ and $\lambda x\in W_k$ for
every $\lambda\in\mathbb R$.  Thus the directed union is a linear subspace,
and $\cS(V)$ is an abstract convexity.

The precise subspace-convexity obstruction is as follows.

\begin{theorem}
\label{thm:subspace-obstruction}
With $\mathbb R$ discretely convex, scalar multiplication on
$(V,\cS(V))$ is factorwise WCP and negation is CP.  Addition on
$(V,\cS(V))$ is factorwise WCP if and only if $V=\{0\}$.  Hence
$(V,\cS(V))$ is a CV space exactly in the zero-dimensional case.
\end{theorem}

\begin{proof}
For every $\lambda\in\mathbb R$ and every linear subspace $W\leq V$,
\[
  h_\lambda^{-1}(W)=
  \begin{cases}
    W,&\lambda\neq0,\\
    V,&\lambda=0.
  \end{cases}
\]
Also $h_\lambda^{-1}(\varnothing)=\varnothing$.  Thus each $h_\lambda$ is
CP, and Proposition~\ref{prop:fixed-scalar} gives WCP of scalar
multiplication; negation is the case $\lambda=-1$.

The zero-space assertion is immediate.  Conversely, suppose $V\neq\{0\}$
and choose $v\neq0$.  At $(v,v)$ take the target CR $D=\{0\}$, which
avoids $2v$.  If addition were WCP, there would be
$M,N\in\cS(V)$ with $v\notin M$, $v\notin N$, and
\begin{equation}\label{eq:subspace-witness}
  M^c+N^c\subseteq V\setminus\{0\}.
\end{equation}
The witnesses are proper linear subspaces or empty sets.  If one is empty,
choose $u$ outside the other.  Otherwise choose $a\notin M$ and
$b\notin N$.  If $a\notin N$ or $b\notin M$, take $u=a$ or $u=b$,
respectively.  In the remaining case $a\in N$ and $b\in M$, and
$u=a+b$ lies in neither subspace: membership in $M$ would imply
$a=u-b\in M$, and membership in $N$ would imply $b=u-a\in N$.
Thus in every case one can choose $u\notin M\cup N$.  Then $u\in M^c$,
$-u\in N^c$, and
$u+(-u)=0$, contradicting \eqref{eq:subspace-witness}.
\end{proof}

Specializing the preceding conclusions gives the finite-dimensional case.

\begin{corollary}\label{cor:rn}
Let $n\geq1$ and $V=\mathbb R^n$.  Addition on $(V,\Conv(V))$ is
factorwise WCP.  With the vector convexity still equal to $\Conv(V)$, scalar
multiplication is factorwise WCP when the scalar field is discretely convex,
but it is not factorwise WCP when the scalar field has ordinary interval
convexity.  Addition on $(V,\cS(V))$ is not factorwise WCP.
\end{corollary}

\begin{proof}
Apply Theorem~\ref{thm:ordinary-addition},
Corollary~\ref{cor:ordinary-discrete},
Theorem~\ref{thm:standard-scalar-obstruction}, and
Theorem~\ref{thm:subspace-obstruction}, respectively.
\end{proof}

We conclude this part with stability under finite products.

\begin{theorem}\label{thm:finite-products}
Let $n\geq1$, and let $(V_i,\cC_i)$ be CV spaces,
$1\leq i\leq n$.  Then
\[
  \left(\prod_{i=1}^{n}V_i,
  \mathop{\boxtimes}_{i=1}^{n}\cC_i\right)
\]
is again such a space under coordinatewise operations.
For $1\leq i\leq n$, let
$\pi_i:\prod_{j=1}^{n}V_j\to V_i$ denote the $i$th coordinate projection.
Then, for every $A\subseteq\prod_{i=1}^{n}V_i$,
\begin{equation}\label{eq:product-hull}
  \co_{\prod_{i=1}^{n}V_i}(A)
  =\prod_{i=1}^{n}\co_{V_i}(\pi_i(A)).
\end{equation}
\end{theorem}

\begin{proof}
By Proposition~\ref{prop:rectangular-convexity}, the rectangular product
family is an abstract convexity.

Fix $x,y\in\prod_{i=1}^{n}V_i$, and let the convex rectangle
$D=\prod_{i=1}^{n}D_i$ avoid $x+y$.  Choose $k$ with
$x_k+y_k\notin D_k$.  Factorwise WCP on $V_k$ gives
$M_k\in\cR_{x_k}$ and $N_k\in\cR_{y_k}$ satisfying
$M_k^c+N_k^c\subseteq D_k^c$.  The cylinders
\[
  M=\pi_k^{-1}(M_k),
  \qquad
  N=\pi_k^{-1}(N_k)
\]
are convex rectangles and are CRs of $x,y$.  Taking complements in the
ambient product, we obtain
\[
  M^c+N^c
  \subseteq\pi_k^{-1}(D_k^c)
  \subseteq D^c.
\]
Thus addition is factorwise WCP.
For every $\lambda\in\mathbb R$, let
$h_{\lambda,i}:V_i\to V_i$ be defined by
$h_{\lambda,i}(x_i)=\lambda x_i$.  Then the coordinatewise fixed-scalar map
$h_\lambda$ satisfies
\[
  h_\lambda^{-1}\left(\prod_{i=1}^{n}D_i\right)
  =\prod_{i=1}^{n}h_{\lambda,i}^{-1}(D_i).
\]
Each factor on the right is convex because $h_{\lambda,i}$ is CP.  Hence
every fixed-scalar map on
$\prod_{i=1}^{n}V_i$ is CP.
Proposition~\ref{prop:fixed-scalar} now gives the scalar-multiplication
axiom, while the case $\lambda=-1$ gives the negation axiom.  Together with
the WCP property of addition proved above, this shows that the product is a
CV space.

Finally, if $A=\varnothing$, then both sides of
\eqref{eq:product-hull} are empty because $n\geq1$.  Suppose
$A\neq\varnothing$.  The rectangle
\[
  P:=\prod_{i=1}^{n}\co_{V_i}(\pi_i(A))
\]
is convex and contains $A$.  If $Q=\prod_{i=1}^{n}C_i$ is any convex rectangle
containing $A$, then $\pi_i(A)\subseteq C_i$ and hence
$\co_{V_i}(\pi_i(A))\subseteq C_i$ for every $i$.  Thus $P\subseteq Q$,
so $P$ is the smallest convex rectangle containing $A$.  This proves
\eqref{eq:product-hull}.
\end{proof}

\begin{remark}
The finite rectangular product has the corresponding product property:
let $(X,\cC_X)$ be an abstract convex space.  A map
\[
  f:(X,\cC_X)\longrightarrow
  \left(\prod_{i=1}^{n}V_i,
  \mathop{\boxtimes}_{i=1}^{n}\cC_i\right)
\]
is CP if and only if every coordinate map
$\pi_i\circ f:(X,\cC_X)\to(V_i,\cC_i)$ is CP.  One direction follows by
testing convex cylinders; the other follows because the inverse image of a
convex rectangle is the finite intersection of the coordinate inverse
images.
\end{remark}

\begin{remark}
Finiteness is essential if the family of all rectangular products is to
satisfy the directed-union axiom without further closure.  To see this within
the category of real vector spaces, equip every copy of $\mathbb R$ with
the discrete convexity and consider $\mathbb R^{\mathbb N}$.  For
$n\geq1$, let
\[
  R_n=\{x=(x_i)_{i\in\mathbb N}:x_i=0\text{ for every }i>n\}.
\]
Each $R_n$ is a convex rectangle, and $R_1\subseteq R_2\subseteq\cdots$.
Their union is the space $c_{00}$ of finite-support real sequences, which
is not a rectangle.  Indeed, every coordinate projection of $c_{00}$ is
all of $\mathbb R$.  Since every nonempty rectangle is the product of its
coordinate projections, a rectangle with the same projections would be the
whole product $\mathbb R^{\mathbb N}$, whereas
$c_{00}\neq\mathbb R^{\mathbb N}$.  Thus the family of all infinite
rectangles is not closed under inclusion-directed unions.
\end{remark}

\section{Core reduction and complement-closed models}
\label{sec:core}

\subsection{The core and the canonical quotient}

\begin{definition}
Let $V$ be a real vector space equipped with an abstract convexity $\cC_V$.
The \emph{zero core}, abbreviated below to the \emph{core}, is
$
  K_V=\co_V(\{0\}).
$
We write $K$ when the ambient space is clear.
This terminology refers to the hull of the zero vector and is unrelated
to the algebraic-interior notion also called the core in classical convex
analysis.
\end{definition}

The definition makes sense for any abstract convexity.  The CV axioms impose
the additional linear structure described next.

\begin{theorem}\label{thm:core}
Let $(V,\cC_V)$ be a CV space and let $K=\co_V(\{0\})$.  Then $K$ is a
real linear subspace,
\begin{equation}\label{eq:singleton-hull}
  \co(\{x\})=x+K\qquad(x\in V),
\end{equation}
and every $C\in\cC_V$ is $K$-saturated:
\begin{equation}\label{eq:k-saturated}
  C+K=C.
\end{equation}
Thus every convex set is a union of cosets of $K$.
\end{theorem}

\begin{proof}
Apply Theorem~\ref{thm:subspace-hulls} to the subspace $\{0\}$.  Translation
invariance gives \eqref{eq:singleton-hull}.  If $x\in C$, then
$x+K=\co(\{x\})\subseteq C$, proving $C+K\subseteq C$; the reverse
inclusion follows from $0\in K$.
\end{proof}

The core also identifies precisely those points that cannot be distinguished
by convex sets.

\begin{proposition}\label{prop:core-indistinguishability}
Let $(V,\cC_V)$ be a CV space and let $K=\co_V(\{0\})$.  For $x,y\in V$,
the following conditions are equivalent:
\begin{enumerate}
  \item $x-y\in K$;
  \item $x\in C$ if and only if $y\in C$ for every $C\in\cC_V$;
  \item $\co_V(\{x\})=\co_V(\{y\})$.
\end{enumerate}
Consequently, convex-set indistinguishability is an equivalence relation on
$V$, and its equivalence class at $x$ is the coset $x+K$.
\end{proposition}

\begin{proof}
Suppose first that $x-y\in K$.  Since $K$ is a linear subspace, both
$x-y$ and $y-x$ belong to $K$.  If $C\in\cC_V$ and $x\in C$, then
$x+K=\co_V(\{x\})\subseteq C$, so $y\in C$.  Interchanging $x$ and $y$
gives the converse implication.  Hence \emph{(1)} implies \emph{(2)}.

Assume \emph{(2)}.  The convex set $\co_V(\{x\})$ contains $x$, and
therefore contains $y$.  Minimality gives
$\co_V(\{y\})\subseteq\co_V(\{x\})$; the symmetric argument gives the
reverse inclusion.  Thus \emph{(2)} implies \emph{(3)}.  Finally,
\emph{(3)} and Theorem~\ref{thm:core} give
\[
  x+K=\co_V(\{x\})=\co_V(\{y\})=y+K,
\]
so $x-y\in K$.  The description of the equivalence classes follows.
\end{proof}

Passing to points with the same membership in every convex set is the usual
point-separation reduction for a set system.  The additional fact here is
linear: Theorem~\ref{thm:core} identifies each equivalence class with a coset
of the subspace $K$, so the set-theoretic quotient is the vector-space
quotient $V/K$.

We use the following standard separation condition from
van de Vel~\cite{vanDeVel1993}.

\begin{definition}\label{def:s1}
An abstract convex space is \emph{$S_1$} if every singleton is convex.
\end{definition}

The core description yields the following $S_1$ characterizations.

\begin{corollary}\label{cor:s1}
Let $(V,\cC_V)$ be a CV space with core $K$.  The following are equivalent:
\[
  (V,\cC_V)\text{ is }S_1;\qquad
  \{0\}\in\cC_V;\qquad
  K=\{0\};\qquad
  \co(\{x\})=\{x\}\text{ for all }x.
\]
\end{corollary}

\begin{proof}
If $(V,\cC_V)$ is $S_1$, then $\{0\}$ is convex, and hence
$K=\co(\{0\})=\{0\}$.  Conversely, if $K=\{0\}$, then
\eqref{eq:singleton-hull} gives
$\co(\{x\})=x+K=\{x\}$ for every $x\in V$.  Since a hull is convex, every
singleton is then convex, so the space is $S_1$.  This also proves the
equivalence with the final condition.
\end{proof}

Let $q:V\to\overline V:=V/K$ be the quotient map and define
\begin{equation}\label{eq:quotient-convexity}
  \overline{\cC}_V
  =\{B\subseteq\overline V:q^{-1}(B)\in\cC_V\}.
\end{equation}

This quotient provides the canonical $S_1$ reduction.

\begin{theorem}\label{thm:canonical-quotient}
Let $(V,\cC_V)$ be a CV space.  The family $\overline{\cC}_V$ is a
convexity and
$(\overline V,\overline{\cC}_V)$ is a CV space.  It is $S_1$, and
\begin{equation}\label{eq:pullback-recovery}
  \cC_V=\{q^{-1}(B):B\in\overline{\cC}_V\}.
\end{equation}
The assignments $C\mapsto q(C)$ and $B\mapsto q^{-1}(B)$ are mutually
inverse bijections between the two convexities.
\end{theorem}

\begin{proof}
We have $q^{-1}(\varnothing)=\varnothing$ and
$q^{-1}(\overline V)=V$.  Moreover, inverse images commute with arbitrary
intersections and with directed unions.  Thus
\eqref{eq:quotient-convexity} is a convexity.

Let $\bar D$ avoid $q(x)+q(y)$ and put $D=q^{-1}(\bar D)$.  Ambient WCP
gives $P\in\cR_x$, $Q\in\cR_y$ with $P^c+Q^c\subseteq D^c$.  By
Theorem~\ref{thm:core}, $P$ and $Q$ are $K$-saturated.  Therefore
$q^{-1}(q(P))=P$ and $q^{-1}(q(Q))=Q$, so $q(P)$ and $q(Q)$ are
quotient-convex.  If $q(x)\in q(P)$, then
$x\in q^{-1}(q(P))=P$, a contradiction; similarly $q(y)\notin q(Q)$.
Thus $q(P),q(Q)$ are quotient CRs, and
$q^{-1}(q(P)^c)=P^c$, $q^{-1}(q(Q)^c)=Q^c$.
If $\bar a\in q(P)^c$ and $\bar b\in q(Q)^c$, choose representatives
$a\in P^c$ and $b\in Q^c$.  Then $a+b\in D^c=q^{-1}(\bar D^c)$, so
$\bar a+\bar b=q(a+b)\in\bar D^c$.  Hence
\[
  q(P)^c+q(Q)^c\subseteq\bar D^c.
\]
Hence quotient addition is WCP.

For every scalar $\lambda$, define
$\overline h_\lambda(q(x))=q(\lambda x)$.  This is well defined because
$K$ is a linear subspace.  For every quotient-convex $B$,
\[
  q^{-1}(\overline h_\lambda^{-1}(B))
  =h_\lambda^{-1}(q^{-1}(B))\in\cC_V.
\]
Thus every quotient homothety is CP.  Proposition~\ref{prop:fixed-scalar}
therefore makes the quotient scalar action factorwise WCP.  The case
$\lambda=-1$ also gives the negation axiom.
Moreover,
\[
  q^{-1}(\{q(x)\})=x+K=\co(\{x\})\in\cC_V,
\]
so the quotient is $S_1$.  Finally, every $C\in\cC_V$ is $K$-saturated,
and therefore $q^{-1}(q(C))=C$, proving the remaining statements.
\end{proof}

\begin{remark}
This quotient works because every convex set is $K$-saturated.  No claim is
made that a quotient by an arbitrary subspace automatically inherits a
WCP-compatible convexity.
\end{remark}

The adjective ``canonical'' is made precise by the following universal
property.

\begin{theorem}\label{thm:core-quotient-universal}
Let $(V,\cC_V)$ be a CV space, let $K_V=\co_V(\{0\})$, and let
$q_V:=q:V\to V/K_V$ be the canonical quotient map.  Then $q_V$ is a
surjective CP linear map.  Moreover, if $(Y,\cC_Y)$ is an $S_1$ CV space
and $T:(V,\cC_V)\to(Y,\cC_Y)$ is a real linear CP map, then there exists a
unique real linear CP map
\[
  \widetilde T:(V/K_V,\overline{\cC}_V)\longrightarrow(Y,\cC_Y)
\]
such that $T=\widetilde T\circ q_V$.  Equivalently, the canonical quotient
is universal among real linear CP maps from $(V,\cC_V)$ into $S_1$ CV
spaces.
\end{theorem}

\begin{proof}
The map $q_V$ is linear and surjective.  If
$B\in\overline{\cC}_V$, then $q_V^{-1}(B)\in\cC_V$ by definition, so
$q_V$ is CP.

Now let $Y$ be $S_1$ and let $T:V\to Y$ be linear and CP.  Since
$\{0\}\in\cC_Y$, we have $\ker T=T^{-1}(\{0\})\in\cC_V$.  The kernel
contains $0$, so
\[
  K_V=\co_V(\{0\})\subseteq\ker T.
\]
Consequently, $\widetilde T(x+K_V):=T(x)$ defines a well-defined linear map
with $T=\widetilde T\circ q_V$.  For $D\in\cC_Y$,
\[
  q_V^{-1}\bigl(\widetilde T^{-1}(D)\bigr)=T^{-1}(D)\in\cC_V,
\]
so the definition of $\overline{\cC}_V$ shows that $\widetilde T$ is CP.
Uniqueness follows from surjectivity of $q_V$.
\end{proof}

\subsection{Convexity-preserving linear maps}

\begin{definition}
A \emph{CP linear map} is a real linear map that is
convexity-preserving.
\end{definition}

The first basic property is hull functoriality.

\begin{proposition}\label{prop:cp-hulls}
If $T:(V,\cC_V)\to(Y,\cC_Y)$ is CP, then, for every $A\subseteq V$,
\begin{equation}\label{eq:cp-hull}
  T(\co_V(A))\subseteq\co_Y(T(A)).
\end{equation}
For a convex isomorphism, equality holds.
\end{proposition}

\begin{proof}
$T^{-1}(\co_Y(T(A)))$ is convex and contains $A$, proving the inclusion.
Apply the same statement to $T^{-1}$ for equality.
\end{proof}

We next give a complete core-quotient criterion for
convexity-preserving linear maps.

\begin{proposition}
\label{prop:core-kernel}
Let $(V,\cC_V)$ and $(Y,\cC_Y)$ be CV spaces, and let
$T:V\to Y$ be a real linear map.  Let $K_V$ and
$K_Y$ be the respective cores, and let $q_V:V\to V/K_V$ and
$q_Y:Y\to Y/K_Y$ be the quotient maps.  Denote the corresponding canonical
quotient convexities by $\overline{\cC}_V$ and $\overline{\cC}_Y$.
The following are equivalent:
\begin{enumerate}
  \item $T$ is CP;
  \item $T(K_V)\subseteq K_Y$, so the formula
  \[
    \overline T:(V/K_V,\overline{\cC}_V)
      \longrightarrow(Y/K_Y,\overline{\cC}_Y),
    \qquad \overline T(x+K_V)=T(x)+K_Y,
  \]
  defines an induced linear map, and this map is CP.
\end{enumerate}
If these conditions hold and $(Y,\cC_Y)$ is $S_1$, then
$\ker T\in\cC_V$.
\end{proposition}

\begin{proof}
Suppose first that $T$ is CP.  Applying Proposition~\ref{prop:cp-hulls} to
$\{0\}$ gives
\[
  T(K_V)=T\bigl(\co_V(\{0\})\bigr)
  \subseteq\co_Y(\{0\})=K_Y.
\]
Hence $\overline T$ is well defined.  If
$B\in\overline{\cC}_Y$, then $q_Y^{-1}(B)\in\cC_Y$, and
\[
  q_V^{-1}\bigl(\overline T^{-1}(B)\bigr)
  =T^{-1}\bigl(q_Y^{-1}(B)\bigr)\in\cC_V.
\]
By the definition of quotient convexity,
$\overline T^{-1}(B)\in\overline{\cC}_V$, so $\overline T$ is CP.

Conversely, suppose that $T(K_V)\subseteq K_Y$ and that the induced map
$\overline T$ is CP.  Let $D\in\cC_Y$.  By
Theorem~\ref{thm:canonical-quotient},
\[
  B:=q_Y(D)\in\overline{\cC}_Y,
  \qquad D=q_Y^{-1}(B).
\]
Therefore
\[
  T^{-1}(D)
  =T^{-1}\bigl(q_Y^{-1}(B)\bigr)
  =q_V^{-1}\bigl(\overline T^{-1}(B)\bigr).
\]
Since $\overline T$ is CP, its inverse image of $B$ belongs to
$\overline{\cC}_V$, and hence $T^{-1}(D)\in\cC_V$.  Thus $T$ is CP.

Finally, if $(Y,\cC_Y)$ is $S_1$, then $\{0\}\in\cC_Y$, so
$\ker T=T^{-1}(\{0\})\in\cC_V$.
\end{proof}

\begin{remark}
The $S_1$ assumption in the kernel statement is essential.  The identity
on a nonzero vector space with the trivial convexity is CP, but its kernel
$\{0\}$ is not convex.  Also, a CP map need not send convex sets to convex
sets: the projection from discretely convex $\mathbb R^2$ to ordinarily
convex $\mathbb R$ is CP, while it maps
$\{(0,0),(1,0)\}$ to the nonconvex set $\{0,1\}$.
\end{remark}

\subsection{Complement-closed convexities}

Call $\cC_V$ \emph{complement-closed} if
$C\in\cC_V$ implies $C^c\in\cC_V$.  Such a convexity is closed under
arbitrary unions as well as arbitrary intersections.

For a real linear subspace $W\leq V$, define
\begin{equation}\label{eq:coset-convexity}
  \cB_W=\{A\subseteq V:A+W=A\}
  =\{\pi_W^{-1}(B):B\subseteq V/W\}.
\end{equation}

We can now state the complement-closed classification.
At the set-theoretic level, closure under complements and arbitrary
intersections also gives closure under arbitrary unions.  The content of the
next result is that compatibility with the vector operations identifies the
resulting blocks with cosets of a linear subspace.  No classification of
arbitrary CV convexities is asserted.

\begin{theorem}
\label{thm:boolean-classification}
Let $V$ be a real vector space.
\begin{enumerate}
  \item If $(V,\cC_V)$ is a CV space and $\cC_V$ is
  complement-closed, then
  \[
    \cC_V=\cB_K,
    \qquad K=\co_V(\{0\}).
  \]
  \item Conversely, for every real linear subspace $W\leq V$, the pair
  $(V,\cB_W)$ is a complement-closed CV space, and its core is $W$.
\end{enumerate}
Thus complement-closed convexities on $V$ that make $V$ a CV space are in
one-to-one correspondence with real linear subspaces of $V$.
\end{theorem}

\begin{proof}
Let $\cC_V$ be complement-closed.  Its canonical $S_1$ quotient
$(V/K,\overline{\cC}_V)$ is also complement-closed: for every
$B\subseteq V/K$,
\[
  q^{-1}(B^c)=\bigl(q^{-1}(B)\bigr)^c.
\]
Complement closure
and arbitrary intersections imply arbitrary unions.  Since every singleton
of $V/K$ is convex, every subset is convex.  Hence
$\overline{\cC}_V=\Pow(V/K)$, and
Theorem~\ref{thm:canonical-quotient} gives $\cC_V=\cB_K$.

Conversely, $\cB_W$ contains $\varnothing$ and $V$ and is closed under
arbitrary unions, intersections, and complements.  Let $D\in\cB_W$ avoid
$x+y$, and put
\[
  P=V\setminus(x+W),\qquad Q=V\setminus(y+W).
\]
Then $P,Q$ are CRs of $x,y$, and
\[
  P^c+Q^c=(x+W)+(y+W)=x+y+W\subseteq D^c.
\]
Thus addition is WCP.  For every scalar $\lambda$, the inverse image $E$
of a $W$-saturated set under $h_\lambda$ is $W$-saturated.  Indeed, if
$x\in E$ and $w\in W$, then
$\lambda(x+w)=\lambda x+\lambda w$ belongs to the same $W$-coset as
$\lambda x$, so $x+w\in E$.  Hence $E+W\subseteq E$, while the reverse
inclusion follows from $0\in W$.  Thus every $h_\lambda$ is CP.
Proposition~\ref{prop:fixed-scalar} gives \emph{(DV3)}, while $h_{-1}$ gives
\emph{(DV2)}.  Hence $(V,\cB_W)$ is a CV space.
Finally, $W$ is the smallest $W$-saturated set containing $0$, so it is the
core.
\end{proof}

\begin{remark}
The strength of Theorem~\ref{thm:boolean-classification} comes from
the additional Boolean-type closure assumption.  After passage to the
canonical $S_1$ quotient, complement closure forces every subset to be
convex.  Without complement closure, no such general classification is
claimed.
\end{remark}

The classification also determines order and separation.

\begin{corollary}\label{cor:boolean-order}
Let $V$ be a real vector space.  For subspaces $W_1,W_2\leq V$,
\[
  W_1\subseteq W_2
  \quad\Longleftrightarrow\quad
  \cB_{W_2}\subseteq\cB_{W_1}.
\]
Furthermore,
\[
  \cB_{\{0\}}=\Pow(V),\qquad
  \cB_V=\{\varnothing,V\},
\]
and $(V,\cB_W)$ is $S_1$ if and only if $W=\{0\}$.
\end{corollary}

\begin{proof}
If $W_1\subseteq W_2$, then every $W_2$-saturated set is
$W_1$-saturated, so $\cB_{W_2}\subseteq\cB_{W_1}$.  Conversely, suppose
$\cB_{W_2}\subseteq\cB_{W_1}$.  Since $W_2\in\cB_{W_2}$, it follows that
$W_2$ is $W_1$-saturated; because $0\in W_2$, this implies
$W_1\subseteq W_2$.  The two extreme cases and the $S_1$ statement follow from
Theorem~\ref{thm:boolean-classification} and
Corollary~\ref{cor:s1}.
\end{proof}

It also gives a concrete criterion for linear maps between Boolean models.

\begin{corollary}
\label{cor:boolean-maps}
Let $V$ and $Y$ be real vector spaces, let $W\leq V$ and $Z\leq Y$, and
let $T:V\to Y$ be linear.  Then
\[
  T:(V,\cB_W)\to(Y,\cB_Z)\text{ is CP}
  \quad\Longleftrightarrow\quad T(W)\subseteq Z.
\]
If $T$ is bijective, it is a convex isomorphism if and only if $T(W)=Z$.
\end{corollary}

\begin{proof}
If $T(W)\subseteq Z$, the inverse image of every $Z$-saturated set is
$W$-saturated.  Conversely, if $T$ is CP, then $T^{-1}(Z)$ is
$W$-saturated and contains $0$, so it contains $W$.  This is equivalent to
$T(W)\subseteq Z$.  Apply the same criterion to $T^{-1}$ for the final
statement.
\end{proof}

The corresponding hull formula in a Boolean model is equally explicit.

\begin{corollary}\label{cor:boolean-hull}
Let $V$ be a real vector space and let $W\leq V$.  For every $A\subseteq V$,
$
  \co_{\cB_W}(A)=A+W.
$
\end{corollary}

\begin{proof}
$A+W$ is $W$-saturated and contains $A$, and every $W$-saturated set
containing $A$ contains $A+W$.
\end{proof}

The preceding classification and hull formula admit the following
coset-convexity example.

\begin{example}\label{ex:cosets}
Let $V=\mathbb R^2$ and $W=\mathbb R\times\{0\}$.  The convex sets of
$\cB_W$ are precisely the arbitrary unions of horizontal affine lines.
This is a nontrivial complement-closed example, and
$\co_{\cB_W}(A)=A+W$.
\end{example}

The next example uses an output-indistinguishable bias direction in
$\mathbb R^3$ to illustrate its quotient.  It is entirely algebraic and
requires no topological closure or probability model.

\begin{example}
\label{ex:unobservable-bias}
Let $V=\mathbb R^3$, let $e_3=(0,0,1)$, and put
$
  W=\operatorname{span}\{e_3\}.
$
Endow $V$ with the coset convexity
\[
  \cB_W=\{A\subseteq V:A+W=A\}
  =\{q^{-1}(B):B\subseteq V/W\},
\]
where $q:V\to V/W$ is the quotient map.  Its convex sets are precisely
the unions of affine lines parallel to the third coordinate axis.
Theorem~\ref{thm:boolean-classification} shows that $(V,\cB_W)$ is a
complement-closed CV space with core $K_V=W$.  Hence its canonical
$S_1$ reduction is the output-equivalence quotient $V/W$ of the state space,
equipped here with the discrete convexity.

Consider the observation map
\[
  H:V\longrightarrow\mathbb R^2,
  \qquad H(x_1,x_2,x_3)=(x_1,x_2),
\]
where the target has the discrete convexity.  With respect to this
observation map, the third-coordinate bias is invisible:
$\ker H=W$.  Thus adding any $w\in W$ does not change the output.
Since $\cD_{\mathbb R^2}=\cB_{\{0\}}$,
Corollary~\ref{cor:boolean-maps} implies that
$H:(V,\cB_W)\to(\mathbb R^2,\cD_{\mathbb R^2})$ is a CP linear map.
It factors as
\[
  H=\overline H\circ q,
  \qquad
  \overline H:(V/W,\cD_{V/W})
    \longrightarrow(\mathbb R^2,\cD_{\mathbb R^2}),
  \qquad \overline H(x+W)=H(x),
\]
and $\overline H$ is a linear convex isomorphism.
Thus the observation determines the quotient state exactly, although it
does not determine a unique state in $V$.  For example,
\[
  x=(1,-2,0),\qquad x'=(1,-2,5)
\]
satisfy $x'-x=5e_3\in W$ and $H(x)=H(x')=(1,-2)$.  The compatible-state
set is the convex fiber
\[
  H^{-1}(\{(1,-2)\})
  =(1,-2,0)+W=q^{-1}(\{q(x)\}),
\]
which becomes the singleton $\{q(x)\}$ in the canonical quotient.
\end{example}

\section{Concluding remarks and open problems}\label{sec:conclusion}

Equipping the scalar field with the discrete convexity separates the two
sources of compatibility in a convex module.  The scalar-action axiom becomes
equivalent to CP of the fixed homotheties, whereas vector addition retains
the full multivariable WCP condition.  Ordinary vector convexity satisfies
the latter condition in every algebraic dimension.  This positive result is
specific to the choice of scalar convexity: ordinary interval convexity on
$\mathbb R$ makes the scalar action fail the analogous factorwise WCP
condition on every nonzero ordinarily convex vector space.  The subspace
convexity provides a different obstruction, since it is stable under all
homotheties but not under WCP addition outside the zero space.

The hull principle gives a common source for the formulas involving
translations, finite linear combinations, subspaces, and finite products.
The core
\[
  K=\co_V(\{0\})
\]
captures the failure of point separation.  It is a linear subspace, its
cosets are the convex-set-indistinguishability classes, and $V/K$ is the
canonical $S_1$ reduction.  The same quotient describes CP linear maps and
shows that, under complement closure, every compatible convexity is the
coset convexity associated with a linear subspace.

Three questions remain open.
\begin{enumerate}
  \item Classify the $S_1$ convexities on finite-dimensional real vector
  spaces that make $V$ a CV space and have finite Carath\'eodory number; that
  is, for which
  there is an $m\geq1$ such that
  \[
    \co_V(A)=
    \bigcup_{\substack{F\subseteq A\\ |F|\leq m}}\co_V(F)
    \qquad(A\subseteq V).
  \]
  Ordinary and discrete convexity provide the basic examples.

  \item For a fixed nonzero real vector space $V$, characterize the
  convexities $\cC_{\mathbb R}$ on $\mathbb R$ for which
  \[
    \mu:(\mathbb R,\cC_{\mathbb R})\times(V,\Conv(V))
       \longrightarrow(V,\Conv(V))
  \]
  is factorwise WCP.  Among them, determine those for which
  $(\mathbb R,\cC_{\mathbb R})$ is also a convex field.  One may also ask for
  a characterization that is uniform in $V$.

  \item Determine whether infinite products admit a natural nonrectangular
  convexity for which the coordinate projections are CP, the coordinatewise
  operations satisfy the CV axioms, and hulls admit a useful product formula.
\end{enumerate}

\section*{Statements and Declarations}

\subsection*{Funding}
The research of Zhen-Yu Xiu was supported by the National Natural Science
Foundation of China under Grant Nos.~12671553 and 12271036.

\subsection*{Competing interests}
The author has no relevant financial or non-financial interests to
disclose.

\subsection*{Author contributions}
Zhen-Yu Xiu conceived and developed the study, verified the mathematical
results, and wrote and approved the manuscript.

\subsection*{Data availability}
No datasets were generated or analyzed during the current study.

\end{document}